\documentclass[11pt]{amsart}
\usepackage[T1]{fontenc}
\usepackage{amsmath,amssymb,mathtools,microtype}
\usepackage[margin=1.1in]{geometry}
\usepackage[colorlinks=true,allcolors=blue]{hyperref}
\newtheorem{theorem}{Theorem}[section]
\newtheorem{lemma}[theorem]{Lemma}
\newtheorem{proposition}[theorem]{Proposition}
\newtheorem{corollary}[theorem]{Corollary}
\theoremstyle{definition}
\newtheorem{example}[theorem]{Example}
\newtheorem{remark}[theorem]{Remark}
\newcommand{\one}{\mathbf 1}
\newcommand{\N}{\mathbb N}
\newcommand{\X}{\mathcal X}
\newcommand{\Y}{\mathcal Y}
\newcommand{\Pnorm}{\mathfrak P}
\newcommand{\Knorm}{\mathfrak K}
\newcommand{\Rnorm}{\mathfrak R}

\title[Overlap and simultaneous projections]{Overlap and simultaneous projections for weighted sequence spaces with unequal exponents}
\author{Asad Ullah}

\begin{document}
\begin{abstract}
We study the subspaces of sequences constant on the members of a
countable partition. For a finite family of weighted sequence spaces
with possibly different exponents in $(1,\infty)$, the best simultaneous
projection norm equals the best comparison constant for the sum
$K$-functional. One choice of endpoint scales on each block determines
this constant, even when the blocks are infinite. For two endpoints we
determine the sharp upper and lower envelopes of the normalized real
interpolation norm of a block indicator at fixed overlap. The upper
envelope reduces to an optimization over two-point probability vectors.
The lower envelope is approached on three points. We deduce a
single-parameter criterion for interpolation of the block-constant
subspaces and give a quantitative converse to the projection estimate.
\end{abstract}
\maketitle

\section{Introduction}

Let two observers assign probability vectors $P$ and $Q$ to the same
countable set. The constant sequence has norm one for each observer,
whatever finite exponents they use. A decomposition of the constant
into two nonconstant sequences can nevertheless be inexpensive. On
coordinates where $P$ is small one places most of the constant in the
first summand, and on the remaining coordinates one uses the second.
The cost of this decomposition controls both the norm of a common
average and the loss incurred by real interpolation.

The concluding questions of that paper concern, among
other matters, infinite blocks, unequal exponents and the sharp power
in the real interpolation estimate. Here we work with the ordinary
sum functional. Its dual unit ball is an intersection, a fact which
allows us to treat unequal exponents without choosing a common power
for the endpoint costs.

The distinction between a decomposition in the ambient spaces and one
that respects a measurability constraint occurs also in the variable
exponent setting. considers opposing exponent
profiles on atoms of a sub-$\sigma$-algebra. For adapted sequences,
 uses a decomposition preserving adaptedness.
Here each exponent is constant within its own endpoint, and the
weights may vary freely from coordinate to coordinate. We use the
real method with the conventions of Bergh and L\"ofstr\"om \cite{BL}.

For a pair of probability vectors define
\[
 \delta=\sum_x\min(P(x),Q(x)),\qquad
 a=\frac{1-\theta}{p_0},\qquad b=\frac{\theta}{p_1}.
\]
Write $R$ for the ambient real interpolation norm of the constant
divided by its intrinsic norm. Our estimates imply
\[
 \delta^{a+b}\le R\le
 2^{1/\min(1,q)}\delta^{\min(a,b)}.
\]
Both powers are optimal, including when $q<1$. The two exponents
describe different extremal configurations. A common part separated
from the remaining mass gives the smallest possible norm. At the
opposite extreme, merging all coordinates according to which weight
is smaller can only increase the norm. This leads to an exact
one-variable formula for the upper envelope.

\section{A block test for the sum functional}

Let $\Omega$ be countable and let $(B_k)_{k\in\N}$ be a partition
into nonempty finite or countably infinite sets. A finite partition
is allowed. Fix $m\ge2$ and $1<p_j<\infty$ for $1\le j\le m$.
Assume
\[
 0<w_j(x)<\infty,\qquad 0<W_{jk}:=\sum_{x\in B_k}w_j(x)<\infty.
\]
Define $X_j=\ell^{p_j}(\Omega,w_j)$ with
$\|f\|_{X_j}^{p_j}=\sum_x w_j(x)|f(x)|^{p_j}$.
Let $Y_j$ be its closed subspace of block-constant sequences.
All spaces embed continuously into the space of sequences with
coordinatewise convergence. Write $\X=(X_j)_j$, $\Y=(Y_j)_j$.
For $t_j>0$ let
\[
 K(t,f;\X)=\inf_{\sum_j f_j=f}\sum_j t_j\|f_j\|_{X_j}.
\]
The same definition applies to $\Y$. Use the constants
\[
 \Knorm=\sup_{t_j>0,\ 0\ne f\in\sum Y_j}
 \frac{K(t,f;\Y)}{K(t,f;\X)},\qquad
 \Pnorm=\inf_T\max_j\|T:X_j\to X_j\|,
\]
where $T$ is linear on $\sum X_j$, maps $X_j$ into $Y_j$ and
fixes each $Y_j$. An empty infimum is infinite. Put
\[
 P_{jk}(x)=w_j(x)/W_{jk}\quad(x\in B_k),\quad
 E_{jk}=\ell^{p_j}(B_k,P_{jk}),\quad
 \kappa_k=\inf_{\sum_j g_j=\one_{B_k}}\sum_j\|g_j\|_{E_{jk}}.
\]
Here the last identity is imposed only on $B_k$.

\begin{theorem}\label{main}
For the preceding family,
\[
 \boxed{\displaystyle \Pnorm=\Knorm=\sup_k\kappa_k^{-1}.}
\]
If the right side is finite, a positive blockwise averaging operator
attains it. For every block there exists a probability vector $c_k$
such that, writing $p_j'=p_j/(p_j-1)$,
\begin{equation}\label{dual}
 \kappa_k^{-1}=
 \min_{\substack{c\ge0\\\sum_{B_k}c=1}}
 \max_j\left(\sum_{x\in B_k}
 c(x)^{p_j'}P_{jk}(x)^{1-p_j'}\right)^{1/p_j'}.
\end{equation}
The minimum is attained at $c_k$.
\end{theorem}
\begin{proof}
Fix $k$ and omit it from the notation. Equip $\sum E_j$ with
the sum norm
\[
 N(g)=\inf_{\sum g_j=g}\sum_j\|g_j\|_{E_j}.
\]
For each fixed coordinate $x$,
\[
 |g(x)|\le\max_j P_j(x)^{-1/p_j}\sum_j\|g_j\|_{E_j}.
\]
Thus $N$ separates points and $0<\kappa=N(\one)\le1$.
A functional on this normed sum has norm equal to the maximum
of its restriction norms. One inequality follows by testing a
single summand and the other by applying the triangle inequality to
each decomposition.

The functional $a\one\mapsto a$ has norm $\kappa^{-1}$ on the
constant line. Hahn--Banach extends it with the same norm.
Its values $d(x)$ on the coordinate vectors determine the same
coefficient sequence on every endpoint since finitely supported
sequences are dense in each $E_j$. Weighted $\ell^p$ duality gives
the norms in \eqref{dual} with $|d|$ in place of $c$.
H\"older's inequality against the constant shows $\sum|d|<\infty$,
and $\sum d=1$. Replacing $d$ by $|d|/\sum|d|$ preserves the
value on constants and cannot increase any restriction norm.
Conversely, any vector with finite displayed maximum defines a
functional on the sum by absolute convergence on each summand.
Its norm is at least $\kappa^{-1}$ by evaluation on $\one$.
This proves \eqref{dual}, including attainment.

Suppose $M=\sup_k\kappa_k^{-1}<\infty$. Define
\[
 (Tf)(x)=\sum_{y\in B_k}c_k(y)f(y),\qquad x\in B_k.
\]
The series converges absolutely for each $f\in\sum X_j$ by the
preceding endpoint bounds. For $f\in X_j$,
\[
 \|Tf\|_{X_j}^{p_j}
 \le M^{p_j}\sum_k W_{jk}\|f|_{B_k}\|_{E_{jk}}^{p_j}
 =M^{p_j}\|f\|_{X_j}^{p_j}.
\]
This operator fixes the block constants, so $\Pnorm\le M$.
Applying any admissible projection to a decomposition gives
$\Knorm\le\Pnorm$.

Finally, restriction by multiplication with $\one_{B_k}$ is
contractive on every $X_j$ and $Y_j$. Thus for $f=\one_{B_k}$
both infima can be computed on the block alone.
Choose $t_j=W_{jk}^{-1/p_j}$. The ambient value is then $\kappa_k$,
whereas the intrinsic value is $\inf_{\sum a_j=1}\sum|a_j|=1$.
Consequently $\Knorm\ge M$, which also covers $M=\infty$.
\end{proof}

\section{Overlap and partitions}

For one normalized block suppress $k$ and define
\[
 \delta=\sum_x\min_j P_j(x),\qquad
 D=\inf_{\Omega_B=A_1\dot\cup\cdots\dot\cup A_m}
               \sum_j P_j(A_j)^{1/p_j},
\]
where $\Omega_B$ denotes the block and empty cells are allowed.
Let $p_-=\min_j p_j$ and $p_+=\max_j p_j$.

\begin{proposition}\label{overlap}
The following bounds hold:
\[
 D/m\le\kappa\le D,\qquad
 \delta^{1/p_-}\le\kappa\le D
 \le m^{1-1/p_+}\delta^{1/p_+}.
\]
In particular, a common bounded projection exists exactly when
$\inf_k\delta_k>0$.
\end{proposition}
\begin{proof}
Indicators of partition cells give admissible decompositions.
Conversely, given $\sum g_j=\one$, assign each coordinate to
the first index with $|g_j(x)|\ge1/m$. Then
$P_j(A_j)^{1/p_j}\le m\|g_j\|_{E_j}$.
To get the upper bound in terms of overlap, assign each coordinate
to the first minimizing $P_j(x)$. Now $\sum P_j(A_j)=\delta$.
Since $u^{1/p_j}\le u^{1/p_+}$ on $[0,1]$, concavity gives the claim.

Put $H(x)=\min_j P_j(x)$ and $c=H/\delta$. For each $j$,
\[
 \sum_x c(x)^{p_j'}P_j(x)^{1-p_j'}
 =\delta^{-p_j'}\sum_x H(x)(H(x)/P_j(x))^{p_j'-1}
 \le\delta^{1-p_j'}.
\]
Taking roots and using \eqref{dual} yields
$\kappa^{-1}\le\max_j\delta^{-1/p_j}=\delta^{-1/p_-}$.
The final assertion follows from Theorem~\ref{main}.
\end{proof}

\begin{remark}
The same proof gives a weighted partition test at arbitrary scales.
For $D(t)=\inf_{(A_j)}\sum t_j P_j(A_j)^{1/p_j}$ one has
$D(t)/m\le K(t,\one;(E_j))\le D(t)$. This estimate uses no
convexity. In particular the partition argument itself remains
valid for positive exponents below one, although the duality proof
of Theorem~\ref{main} does not extend to that range.
\end{remark}

\section{Sharp envelopes for the real method}

We now number the two endpoints $0,1$. On one normalized block
write $P=P_0$, $Q=P_1$, and $K(t)=K((1,t),\one;(E_0,E_1))$.
Fix $0<\theta<1$ and $0<q\le\infty$. For nonnegative functions put
\[
 \Phi(F)=\|t^{-\theta}F(t)\|_{L^q((0,\infty),dt/t)},\quad
 c_{\theta,q}=\Phi(\min(1,t)),\quad R(P,Q)=\Phi(K)/c_{\theta,q}.
\]
For finite $q$ splitting at one gives
$c_{\theta,q}=(q\theta(1-\theta))^{-1/q}$, and
$c_{\theta,\infty}=1$. Substitution $t=(A/B)u$ gives
\begin{equation}\label{scale}
 \Phi(\min(A,tB))=c_{\theta,q}A^{1-\theta}B^\theta .
\end{equation}
This holds for $A,B>0$ and extends to zero by inspection. Write
$\rho=\min(1,q)$, $a=(1-\theta)/p_0$ and $b=\theta/p_1$.
The $\rho$th power of $\Phi$ is subadditive by Minkowski's
inequality for $q\ge1$ and scalar subadditivity for $q<1$.

We will use the elementary formula
\begin{equation}\label{clip}
 K(t)=\inf_{0\le u\le1}
 \left\{\left(\sum P u^{p_0}\right)^{1/p_0}
       +t\left(\sum Q(1-u)^{p_1}\right)^{1/p_1}\right\}.
\end{equation}
Indeed for any complex decomposition $g+(1-g)=1$,
$u=\min(1,|g|)$ satisfies $u\le |g|$ and $1-u\le|1-g|$.
The reverse inequality follows by using the indicated real
decompositions. Formula \eqref{clip} also defines the numerical
functional at zero weights, which will only be used for limits.

\begin{lemma}\label{continuity}
On any fixed finite alphabet $R$ extends continuously to pairs of
nonnegative probability vectors by \eqref{clip}.
\end{lemma}
\begin{proof}
For fixed $t$ the objective in \eqref{clip} is jointly continuous
on a compact product of two simplexes and a cube. Uniform continuity
gives convergence of the minima, uniformly for $t$ in compact
intervals. The bound $K(t)\le\min(1,t)$ supplies an integrable
majorant after weighting and raising to any finite $q$.
For $q=\infty$ the weighted majorant tends to zero at both ends,
so uniform convergence on compact intervals suffices.
\end{proof}

\begin{theorem}\label{envelope}
Fix $0<d\le1$. Over all strictly positive probability pairs on
finite or countable alphabets with $\delta=d$ one has
\begin{align}
 \inf R(P,Q)&=d^{a+b},\label{low}\\
 \sup R(P,Q)&=\max_{0\le s\le d}
 R\big((s,1-s),(1-d+s,d-s)\big).\label{high}
\end{align}
The right side of \eqref{high} lies between $d^{\min(a,b)}$
and $2^{1/\rho}d^{\min(a,b)}$. Both powers in these estimates
are optimal as $d\downarrow0$.
\end{theorem}
\begin{proof}
Take $H=\min(P,Q)$ and let $\nu=H/d$. For any $u$ in \eqref{clip},
writing $z=\sum\nu u$, H\"older gives
\[
 \|u\|_{E_0}\ge d^{1/p_0}z,\qquad
 \|1-u\|_{E_1}\ge d^{1/p_1}(1-z).
\]
Thus $K(t)\ge\min(d^{1/p_0},td^{1/p_1})$. Equation \eqref{scale}
gives the lower bound. For $d<1$ consider the limiting pair
\[
 P_*=(d,1-d,0),\qquad Q_*=(d,0,1-d).
\]
Set $u=0$ on the second point and $u=1$ on the third.
The first point can be assigned wholly to the cheaper endpoint.
This attains the pointwise lower bound. To preserve the exact overlap
with positive coordinates use, for $0<\epsilon<d/2$,
\[
 P_\epsilon=(d-2\epsilon,1-d+\epsilon,\epsilon),\qquad
 Q_\epsilon=(d-2\epsilon,\epsilon,1-d+\epsilon).
\]
Their overlap is $d$ and Lemma~\ref{continuity} proves \eqref{low}.

For the upper envelope let $A=\{P\le Q\}$, $s=P(A)$.
Then $Q(A^c)=d-s$. Restricting the infimum in \eqref{clip}
to $u$ constant on each cell increases its value and produces
exactly the two-point functional in \eqref{high}. Conversely,
when $d<1$ and $0<s<d$ these two vectors are strictly positive
with overlap $d$. Continuity includes the limiting endpoints and
ensures existence of the maximum. If $d=1$ the vectors coincide,
and the preceding lower bound and $K(t)\le\min(1,t)$ give $R=1$.

For the explicit upper bound, decompose the constant into the two
cell indicators. Each may be placed entirely in either endpoint,
so
\[
 K(t)\le\min(s^{1/p_0},t(1-d+s)^{1/p_1})
       +\min((1-s)^{1/p_0},t(d-s)^{1/p_1}).
\]
By \eqref{scale},
\[
 R^\rho\le [s^a(1-d+s)^b]^\rho+
             [(1-s)^a(d-s)^b]^\rho
 \le d^{a\rho}+d^{b\rho}.
\]
At $s=d$ the second point is free at endpoint one, and the first
costs $\min(d^{1/p_0},t)$. At $s=0$ the first point is free at
endpoint zero, and the second costs $\min(1,td^{1/p_1})$.
These statements follow directly from \eqref{clip} by minimizing
the remaining affine expression. The corresponding normalized
values are $d^a$ and $d^b$. Their maximum proves the lower bound
on the supremum. The limiting constructions for each $d$ can be
approximated within any prescribed relative error, proving sharpness
within the strictly positive class.
\end{proof}

\begin{corollary}\label{unbalanced}
If $a\ne b$, the supremum in \eqref{high} is asymptotic to
$d^{\min(a,b)}$ as $d\downarrow0$.
\end{corollary}
\begin{proof}
Divide the upper estimate $(d^{a\rho}+d^{b\rho})^{1/\rho}$
by the lower estimate $d^{\min(a,b)}$ and pass to the limit.
\end{proof}

\section{The balanced parameter}

When $a=b$, the two parts of the indicator can have the same
interpolation norm while occupying widely separated ranges of $t$.
The resulting constant depends on the fine index.

\begin{theorem}\label{balanced}
Suppose $a=b=\eta$, equivalently $\theta=p_1/(p_0+p_1)$ and
$\eta=1/(p_0+p_1)$. With $1/\infty=0$,
\[
 \lim_{d\downarrow0}d^{-\eta}\sup_{\delta=d}R(P,Q)
 =2^{\max(1/q-\eta,0)}.
\]
\end{theorem}
\begin{proof}
For the binary pair of \eqref{high}, let
\[
 F_1(t)=\min(s^{1/p_0},t(1-d+s)^{1/p_1}),\quad
 F_2(t)=\min((1-s)^{1/p_0},t(d-s)^{1/p_1}).
\]
Restriction to a single coordinate gives $K(t)\ge\max(F_1,F_2)$,
because every decomposition has cost at least its cost there.
The preceding proof gives $K(t)\le F_1+F_2$.
Define $F=F_1\one_{(0,1]}+F_2\one_{(1,\infty)}$.
Then $0\le K-F\le F_2\one_{(0,1]}+F_1\one_{(1,\infty)}$.
The two discarded pieces satisfy
\[
 F_2(t)\le t d^{1/p_1}\quad(t\le1),\qquad
 F_1(t)\le d^{1/p_0}\quad(t>1).
\]
The $\Phi$ norms of these restrictions are bounded by
$C_{\theta,q}d^{1/p_1}$ and $C_{\theta,q}d^{1/p_0}$ respectively,
by integrating the powers of $t$ or taking suprema.
Both are $o(d^\eta)$ uniformly in $s$. In particular
$|\Phi(K)^\rho-\Phi(F)^\rho|\le\Phi(K-F)^\rho=o(d^{\eta\rho})$.
The same bounds allow replacement of each restricted piece by
its full norm. Indeed the difference of the $\rho$th powers is
bounded by the discarded norm to the power $\rho$; after division
by $d^{\eta\rho}$ the scaled quantities stay bounded by
\eqref{scale}, so taking any fixed positive power preserves the
uniform $o(1)$ error.

For finite $q$, disjointness of the two restrictions and
\eqref{scale} now yield, with $u=s/d$,
\[
 d^{-\eta}R=
 \left(u^{\eta q}+(1-u)^{\eta q}\right)^{1/q}+o(1)
\]
uniformly for $0\le u\le1$, since the other factors
$1-d+s$ and $1-s$ tend uniformly to one.
For $q=\infty$ the expression is
$\max(u^\eta,(1-u)^\eta)+o(1)$.
When $\eta q<1$ concavity puts the maximum at $1/2$.
When $\eta q\ge1$ convexity puts a maximum at an endpoint.
The supremum norm case also has maximum one. Uniformity permits
maximization before taking the limit.
\end{proof}

\section{A quantitative converse for real interpolation}

Return to the full pair. Let $\mathcal B$ denote the vector space
of all block-constant sequences, with no summability requirement.
Write $X_{\theta,q}$ and $Y_{\theta,q}$ for the usual real spaces
with norms $\Phi(K(\cdot,f))$, and set
\[
 \Rnorm=\sup_{0\ne f\in Y_{\theta,q}}
 \frac{\|f\|_{Y_{\theta,q}}}{\|f\|_{X_{\theta,q}}}.
\]
The ambient norm never exceeds the intrinsic one.

\begin{theorem}\label{global}
Put $\beta=\min(\theta,1-\theta)$. Then
\[
 2^{-1/\rho}\Pnorm^\beta\le\Rnorm\le\Pnorm.
\]
The following conditions are equivalent:
\begin{enumerate}
\item $\inf_k\delta_k>0$;
\item the pair admits a bounded common projection;
\item the pair of subspaces is $K$-closed;
\item $Y_{\theta,q}=X_{\theta,q}\cap\mathcal B$ as sets for at
least one interior $\theta$ and one $0<q\le\infty$;
\item the equality in (4) holds with equivalent norms for every
such $\theta,q$.
\end{enumerate}
The exponent $\beta$ in the lower estimate cannot be increased
uniformly over the weights.
\end{theorem}
\begin{proof}
For an arbitrary block write $A=W_{0k}^{1/p_0}$, $B=W_{1k}^{1/p_1}$.
The ambient functional of its indicator equals $A K(tB/A)$ with
$K$ the normalized block functional. The intrinsic expression is
$A\min(1,tB/A)$. Substitution in $\Phi$ shows that the ratio of
ambient to intrinsic norms is exactly $R(P_{0k},P_{1k})$.

On a normalized block choose $u$ in \eqref{clip} with
$\|u\|_{E_0}+\|1-u\|_{E_1}\le\kappa+\epsilon$ at $t=1$.
The other two norms are at most one. Testing each part in either
endpoint and applying \eqref{scale} gives
\[
 R^\rho\le(\kappa+\epsilon)^{(1-\theta)\rho}
          +(\kappa+\epsilon)^{\theta\rho}.
\]
Let $\epsilon$ decrease to zero. Since $\kappa\le1$,
$R\le2^{1/\rho}\kappa^\beta$. Testing all indicators and invoking
Theorem~\ref{main} proves the lower bound for $\Rnorm$.
The upper bound follows by applying $\Phi$ to the comparison of
$K$-functionals.

The first three assertions are equivalent by Theorem~\ref{main}
and Proposition~\ref{overlap}. If a bounded projection exists, the
blockwise one constructed above fixes every block-constant element
of the ambient sum, by absolute convergence and normalization.
Projecting decompositions proves (5), and (5) implies (4).
For (4) the identity from $Y_{\theta,q}$ onto
$X_{\theta,q}\cap\mathcal B$ is a continuous bijection of
quasi-Banach spaces. Indeed each coordinate is continuous on the
ambient sum, and the interpolation norm controls $K(1,f)$ by
restriction to $[1,2]$. Hence the block equalities define a closed
subspace. Completeness of real interpolation spaces and the open
mapping theorem for complete metrizable vector spaces give
$\Rnorm<\infty$. The lower estimate implies (2).

To verify sharpness use a single two-point block. At $s=d$ in
\eqref{high} the limiting pair has $\kappa=d^{1/p_0}$ and
$R=d^{(1-\theta)/p_0}$. At $s=0$ the values are
$\kappa=d^{1/p_1}$ and $R=d^{\theta/p_1}$.
Choose the case giving the smaller power of $\kappa$.
For each $d$ approximate by positive vectors within relative error
$d$ in both quantities, using Lemma~\ref{continuity} and continuity
of the minimum at $t=1$. On a single block $\Rnorm=1/R$ and
$\Pnorm=1/\kappa$, proving the assertion as $d\downarrow0$.
\end{proof}

\section{Examples and further questions}
\begin{example}[Equal overlap and different losses]
Take $p_0=2$, $p_1=4$, $\theta=2/3$ and $q=2$.
Then $a=b=1/6$. At overlap $d$ the infimum of the normalized
ambient norm is $d^{1/3}$, while its supremum is asymptotic to
$2^{1/3}d^{1/6}$. Thus overlap alone does not determine the order
of the norm for an arbitrary sequence of blocks.
\end{example}

\begin{example}[Three outcome categories]
A discrete quantile forecast separates observations below, equal
to and above the forecast, as in the audit of Ullah \cite{audit}.
At nominal level $1/2$ consider the two profiles
\[
 P=(1-d+\epsilon,d-2\epsilon,\epsilon),\qquad
 Q=(\epsilon,d-2\epsilon,1-d+\epsilon).
\]
For $0<d<1/2$ and $0<\epsilon<d/2$, each profile violates one
median inequality: the first has probability above $1/2$ below
the forecast and the second has probability above $1/2$ above it.
In the equal mixture both outer probabilities are
$(1-d+2\epsilon)/2<1/2$. The pooled profile therefore satisfies
both inequalities. The pair is a permutation of the construction
in \eqref{low}, so its normalized interpolation norm tends to
$d^{a+b}$ as $\epsilon\downarrow0$ at fixed $d$.
This calculation concerns the two weighted norms on the three
categories. It supplies no sequential error guarantee.
\end{example}

The binary optimization in \eqref{high} remains to be evaluated
at fixed positive overlap for general $p_0,p_1,\theta,q$.
Theorem~\ref{balanced} identifies its leading asymptotic value,
but does not decide uniqueness of the maximizing split.
Another question is whether an analogue of the one-scale test in
Theorem~\ref{main} is available for block subspaces of dimension
greater than one. The Hahn--Banach argument used here extends a
scalar functional on each block, and by itself gives no simultaneous
extension of a vector-valued identity with the same norm.

\section*{Use of generative artificial intelligence}
OpenAI's ChatGPT assisted with preparation of the \LaTeX{} source only.

\end{document}